\pdfoutput=1
\documentclass[letterpaper, 10 pt, conference]{ieeeconf}

\IEEEoverridecommandlockouts    
\usepackage{amsthm}

\usepackage{amsmath}
\usepackage{amssymb,amsfonts,amscd}
\usepackage{mathtools}
\usepackage{bm} 

\usepackage[table]{xcolor}
\usepackage{graphicx}
\usepackage{float}   
\usepackage{enumerate}
\usepackage{booktabs} 
\usepackage{array}   

\newtheorem{theorem}{Theorem}

\newtheorem{proposition}[theorem]{Proposition}
\newtheorem{remark}[theorem]{Remark}
\newtheorem{notation}[theorem]{Notation}

\newcolumntype{L}{>{$}l<{$}} 

\newcommand{\R}{\mathbb{R}}

\newcommand{\Z}{\mathbf{Z}}
\newcommand{\X}{\mathbb{X}}

\newcommand{\M}{\mathcal{M}}

\def\phi{\varphi}
\def\eps{\varepsilon}

\newcommand{\Sin}{s_{\text{in}}}

\newcommand{\dwash}{d_{\text{washout}}}
\newcommand{\mumax}{\mu_{\max}}
\newcommand{\tswitch}{t_{\text{switch}}}

\newcommand{\dd}{\text{d}}
\newcommand{\dt}{\text{d}t}
\newcommand{\du}{\text{d}u}
\newcommand{\dtau}{\text{d}\tau}
\newcommand{\dtheta}{\text{d}\theta}
\newcommand{\partials}[2]{\frac{\partial{#1}}{\partial{#2}}}

\newcommand{\pp  }[1]{\left(#1\right)}
\newcommand{\bb  }[1]{\left[#1\right]}
\newcommand{\cb  }[1]{\left\{#1\right\}}
\newcommand{\abs }[1]{\left\lvert#1\right\rvert}

\newcommand{\bmat}[1]{\begin{bmatrix}#1\end{bmatrix}}

\newcommand{\eval}[1]{\left.#1\right\rvert}

\def\transp#1{{#1}^{\top}}

\def\gperL{g{\cdot}\ell^{-1}}
\def\perhr{h^{-1}}
\def\gperg{g{\cdot}g^{-1}}

\title{\LARGE \bf
Bioreactor state estimation from fluorescence measurements with unknown resource allocation
}

\author{Rand Asswad$^{1}$, Gildas Besançon$^{1}$
\thanks{$^1$Univ. Grenoble Alpes,~CNRS,~Grenoble INP, GIPSA-lab, 
Grenoble, France. email:
\texttt{\{firstname.lastname\}@grenoble-inp.fr}}%
}

\makeatletter
\newcommand{\preprinthdr}[1]{%
    \addtolength{\topmargin}{\headheight}%
    \addtolength{\topmargin}{\headsep}%
    \setlength{\headheight}{12pt}%
    \setlength{\headsep}{18pt}%
    \addtolength{\topmargin}{-\headheight}%
    \addtolength{\topmargin}{-\headsep}%
    \def\ps@preprint{%
        \def\@oddhead{%
            \normalfont\footnotesize
            \MakeUppercase{#1}\hfil\thepage
        }%
        \let\@evenhead\@oddhead
        \let\@oddfoot\@empty
        \let\@evenfoot\@empty
    }%
    \let\ps@titlepagestyle\ps@preprint
    \pagestyle{preprint}%
}
\makeatother

\preprinthdr{Submitted to 2027 European Control Conference}

\makeatletter
\let\NAT@parse\undefined
\makeatother
\definecolor{linkblue}{RGB}{0,0,128}
\usepackage[colorlinks=true,allcolors=linkblue]{hyperref}

\begin{document}

\maketitle

\begin{abstract}
This paper addresses online estimation of microbial growth dynamics in bioreactors from sampled, noisy measurements of a fluorescent reporter protein. A nonlinear growth model is considered, in which the allocation of cellular resources between biomass growth and fluorescent protein synthesis is unknown and time-varying, as induced by optogenetic activation. A non-identifiability result is first established when the growth kinetics are unknown. Assuming then such kinetics as known, the system's conservation properties are exploited to construct a reduced-order asymptotic observer driven by fluorescence estimates, obtained themselves through Kalman filtering. Sufficient conditions are subsequently exhibited for convergence under ideal fluorescence measurements on the one hand, and ultimate boundedness in the presence of bounded reconstruction errors on the other hand. An interval observer is further developed accounting for uncertainty in the Monod parameters and fluorescence measurements, and conditions for state enclosure and ultimate boundedness of the interval widths are derived. Simulations finally illustrate the performance of both approaches and investigate the influence of the dilution rate on observer convergence.
\end{abstract}
 
\section{Introduction}\label{sec:intro}

Monitoring bioprocess reactants in real time is central to bioprocess engineering and control.
However, bioprocess monitoring is a particularly arduous task as very few attributes are actually measurable on-line \cite{luo_2021,bastin_1990,rapaport_2003} and are often available at low sampling frequency \cite{luo_2021}.
In addition, the process dynamics may have uncertain or unknown terms \cite{bastin_1990,rapaport_2003}.
The task is considerably more complex in the case of microbial consortia,
for which there's a growing interest as they have been shown to outperform single-species cultures \cite{rapp_2020,lalwani_2021}.
Indeed, \textit{in situ} measurement of optical density is a standard method for monitoring biomass concentration on-line \cite{luo_2021,clementschitsch_2006} which only reports overall biomass and cannot distinguish between individual species within a consortium \cite{luo_2021,clementschitsch_2006,bertaux_2022}.
This issue can be addressed by measuring fluorescent proteins that are synthesized along the growth of a certain strain within the consortium, which can be measured on-line in a non-invasive manner \cite{luo_2021,clementschitsch_2006,bertaux_2022,asswad_ecc2024}.
In addition, fluorescence synthesis can be engineered to be induced through reversible light activation switches \cite{finkenstadt_2008,benisch_2024} and integrated into optogenetic control systems enabling \textit{in silico} feedback control of gene expression \cite{lalwani_2021,bertaux_2022,kumar_2022}.

Fluorescence measurements are increasingly popular for quantification of biological phenomena in real time \cite{luo_2021,hidde_2010}.
As such, important research efforts have been devoted to mathematically characterize dynamics of fluorescent reporter proteins with respect to their promoters \cite{hidde_2010,pavlou_2022,leveau_2001,finkenstadt_2008}.

In a recent work \cite{asswad_ecc2024}, we have proposed Kalman-based approaches for on-line state estimation of \textit{Escherichia coli} bacteria growth on limiting glucose substrate in a continuous bioreactor from sampled noisy measurements of a fluorescent reporter protein that is synthesized by the bacteria along its growth.
The system is described by a population-level nonlinear growth model and the state is reconstructed robustly in two scenarios: perfect knowledge of the functional form and parameters of the growth law and the lack thereof.
However, the portion of resources dedicated to fluorescent protein synthesis was considered known and constant, which is not the case when the fluorescence synthesis is induced through optogenetic activation for population-level models of low dimensions.

In this paper, we consider the resource allocation for fluorescent protein synthesis to be unknown and time-varying. We analyze the system's identifiability from fluorescent measurements alone, and propose two approaches for asymptotic state estimation exploiting the system's structural conservation property \cite{bastin_1990,rapaport_2003,asswad_ecc2024}.
We propose an asymptotic estimation pipeline in the case of sampled noisy measurements based on a Kalman-based Bayesian regulation approach which enables on-line reconstruction of the state and the resource allocation factor.
In the second approach we propose an asymptotic interval observer with uncertain growth kinetics and restrict the unmeasured states to small intervals.
In both cases, we provide sufficient conditions for the observers convergence under suitable assumptions and demonstrate their performance in simulation.

The paper is organized as follows. Section~\ref{sec:model} introduces the growth model from \cite{asswad_ecc2024} and analyses the estimation problem.
Section~\ref{sec:pipeline} is dedicated to present and analyze the asymptotic observer pipeline. The interval observer is explored in Section~\ref{sec:interval-observer}.
Simulations are presented and discussed in Section~\ref{sec:results},
and finally, conclusions are drawn in Section~\ref{sec:conclusions}.

\section{Growth model and state estimation}\label{sec:model}

We consider the model introduced in \cite{asswad_ecc2024} for growth of \textit{E.~coli}
bacteria on glucose limiting substrate in a continuously-stirred tank bioreactor.
The bacterial strain is engineered to synthesize fluorescent protein along its growth
under optogenetic activation \cite{finkenstadt_2008,benisch_2024}.

We denote by $s(t)$, $b(t)$, and $f(t)$, the substrate, bacteria,
and fluorescent protein concentrations respectively, measured in $[\gperL]$.
The system is described by the state vector $x=\transp{[s,b,f]}\in\X=\R_+^3$,
whose dynamics are
\begin{subequations}\label{eq:dyn}
\begin{alignat}{3}
    \dot{s}&=-\frac{1}{\gamma} \mu(x,t)b + d(t)(\Sin - s), \label{eq:dyn-s}\\
    \dot{b}&=[1-\alpha(t)]     \mu(x,t)b - d(t)b,          \label{eq:dyn-b}\\
    \dot{f}&=\alpha(t)\beta    \mu(x,t)b - d(t)f,          \label{eq:dyn-f}
\end{alignat}
\end{subequations}
where $\mu(x,t)$ denotes the specific growth rate, which may depend on state variables
and potentially other unmodeled quantities (\textit{e.g.} pH level, temperature).
Here, $\gamma>0$ is the growth yield coefficient, $\beta>0$ is the fluorescence synthesis yield,
and $\Sin>0$ is the influent substrate concentration.
The bioreactor dilution rate $d(t)\geq0$ is a known system input, and $\alpha(t)\in[0,1]$
represents the fraction of cellular resources allocated to fluorescent protein synthesis
and is treated as an unknown system input.

We define $\M$ the set of locally Lipschitz functions $\mu$
such that $0\leq\mu(x,t)\leq\mumax$ for all $t\geq0,x\in\X$, and $\mu(0,b,f,t)=0$.
The last condition guarantees that $\X$ is positively invariant under \eqref{eq:dyn} since
\begin{equation*}
\eval{\dot{s}}_{s=0}=d(t)\Sin\geq0,
\eval{\dot{b}}_{b=0}=0,
\eval{\dot{f}}_{f=0}=\alpha(t)\beta\mu(x,t)b\geq0.
\end{equation*}

In this sequel, we focus on reconstructing the system's state $x(t)\in\X$ as well as the
resource allocation factor $\alpha(t)\in[0,1]$ from fluorescence measurements $f(t)$ in real time, and we call \emph{identifiable} such a system for which this problem has a unique solution.
\begin{proposition}\label{prop:non-identifiability}
For a given set of initial conditions $x(0)\in\X$, the system \eqref{eq:dyn} is not uniquely
identifiable from only fluorescent measurements when the growth function $\mu\in\M$ is unknown.
\end{proposition}
\begin{proof}
Let $x(t)\in\X$ be a state trajectory that satisfies \eqref{eq:dyn} for an admissible $\mu\in\M$
for all $t\geq0$ with initial state $x(0)\in\X$.
By defining the fluorescence synthesis rate $q(t)=\alpha(t)\mu(x,t)b(t)$,
the system \eqref{eq:dyn} rewrites as
\begin{subequations}\label{eq:dyn-q}
\begin{align}
    \dot{s}&= -\mu(x,t)b/\gamma + d(t)(\Sin - s), \label{eq:dyn-q-s}\\
    \dot{b}&= \mu(x,t)b - q(t) - d(t)b,                   \label{eq:dyn-q-b}\\
    \dot{f}&= \beta q(t) - d(t)f,                         \label{eq:dyn-q-f}
\end{align}
\end{subequations}
Assuming $\mu(x,t)b(t)>0$ for all $t\geq0$, we consider a distinct trajectory $\bar{x}(t)$
for $t\geq 0$, with $\bar{x}(0)=x(0)$ that satisfies \eqref{eq:dyn-q} for a different
growth function $\bar{\mu}\in\M$ but identical fluorescence synthesis
$q(t)=\bar\alpha(t)\bar\mu(\bar x,t)\bar{b}$ for all $t\geq0$, with $\bar\mu\neq\mu$ and $\bar\alpha\neq\alpha$.
By construction, $\bar{f}(t)=f(t)$ for all $t\geq0$ since $\bar{f}(0)=f(0)$ and they have
identical trajectories given by \eqref{eq:dyn-q-f}.
Nevertheless, trajectories of $\bar{s}$, $\bar{b}$, and $\bar\alpha$ are different from
those of $s$, $b$, and $\alpha$ given that \eqref{eq:dyn-q-s}-\eqref{eq:dyn-q-b} differ
in the growth term $\bar\mu(\bar{x},t)\bar{b}$ for $\bar{x}(t)\neq x(t)$.
Moreover, the resource allocation trajectory $\bar{\alpha}$ can be recovered as
\begin{equation*}
    \bar\alpha(t)=\frac{q(t)}{\bar\mu(\bar{x},t)\bar{b}} = 
    \alpha(t) \frac{\mu(x,t)b}{\bar\mu(\bar{x},t)\bar{b}} \neq \alpha(t).
\end{equation*}
An illustration is provided in the appendix.
\end{proof}

In light of this result, we assume the specific known rate $\mu\in\M$ is known and is a function of the substrate concentration $\mu(s)$ with $\mu(0)=0$.
In particular, we choose to fit bacterial growth to the well-known Monod law given by
\begin{equation}\label{eq:monod}
\mu(s)=\frac{\mumax s}{k_s + s}.
\end{equation}

In order to go around the unknown resource allocation factor $\alpha(t)\in[0,1]$,
we transform the system's coordinates into $z=\transp{[\sigma,\xi,f]}$ with
\begin{equation}\label{eq:phi}
\sigma=s+\frac{b}{\gamma}+\frac{f}{\beta\gamma}
\quad\text{and}\quad
\xi = b + \frac{f}{\beta}.
\end{equation}
This defines the linear bijection $\phi:\X\to\Z$, with
$\Z=\phi(\X)=\cb{(\sigma,\xi,f)\in\R_+^3,\ f/\beta\leq\xi\leq\gamma\sigma}$,
whose inverse is given by
\begin{equation}\label{eq:phi-inverse}
x=\phi^{-1}(z)=\transp{\left[\sigma-\frac{\xi}{\gamma}, \xi-\frac{f}{\beta},f\right]}.
\end{equation}

By defining the total growth rate as
\begin{equation}\label{eq:r}
r(z)=\mu\big(s(\sigma,\xi)\big)b(\xi,f)
=\mu\pp{\sigma-\frac{\xi}{\gamma}} \pp{\xi-\frac{f}{\beta}},
\end{equation}
the dynamics of $z$ follow from \eqref{eq:dyn}:
\begin{subequations}\label{eq:z-dyn}
\begin{align}
    \dot{\sigma}&=d(t)(\Sin-\sigma),                \label{eq:z-dyn-sig}\\
    \dot{\xi}&=r(z)-d(t)\xi,                        \label{eq:z-dyn-xi}\\
    \dot{f}&=\alpha(t)\beta r(z)-d(t)f.  \label{eq:z-dyn-f}
\end{align}
\end{subequations}
The resulting system \eqref{eq:dyn} enjoys useful properties.
Namely, the dynamics of $\sigma$ are independent of the other state variables, and is bilinear with respect to the system's state and input.
Indeed, the variable is a reaction-invariant quantity, \textit{i.e.} is independent of the (nonlinear) biochemical reaction, also referred to in literature as a conservation variable~\cite{heinrich_1996,asswad_ecc2024}.
Moreover, the dynamics of the unmeasured states $(\sigma,\xi)$ are independent of the unknown resource allocation $\alpha(t)$ which only appears in the dynamics of the measured state $f(t)$: this motivates the estimation approaches developed in the following sections.

\section{Asymptotic estimation pipeline}\label{sec:pipeline}

We propose in this section an estimation pipeline from discrete
noisy fluorescence measurements.
Measurements at times $t_0<t_1<\ldots<t_N$ are expressed as
\begin{equation}
y_k = f(t_k) + v_k
\end{equation}
where $v_k$ is a white noise of variance $R_k>0$.
We construct an estimation pipeline that consists of three steps:
(i) reconstruction of a continuous fluorescence signal $\hat{f}(t)$ from noisy measurements $y_k$,
(ii) asymptotic estimation of the unmeasured variables $\sigma(t)$ and $\xi(t)$,
and finally (iii) reconstruction of the original state $x(t)$ and the resource allocation factor $\alpha(t)$.

\subsection{Fluorescence reconstruction}\label{subsec:smoothing}

We calculate a continuous $\hat{f}(t)$ signal from the noisy measurements
$y_k$ using the Kalman-based regularization method presented in
\cite{asswad_ecc2024} in the same spirit of \cite{denicolao_2003}.
The method introduces a second-order linear stochastic model for the
fluorescence trajectory, $\ddot{f}(t)=\kappa \eta(t)$ where $\eta(t)$ is a Gaussian white
noise process, or equivalently the formal time derivative of a Wiener process $W_t$, and $\kappa>0$ determines the intensity of the stochastic excitation.
By defining $x_f=\transp{[f,\dot{f}]}$, we write the corresponding stochastic
differential equation as 
\begin{equation}\label{eq:smoother}
\dd x_f = A_f x_f\dt + G_f\dd W_t,\quad y_k=C_f x_f(t_k)+v_k,
\end{equation}
with
$$A_f=\bmat{0&1\\0&0},\quad G_f=\bmat{0\\\kappa},\quad C_f=\bmat{1&0},$$
hence providing a model for the underlying data-generating process $f$ that is agnostic to its biologically-informed dynamics \eqref{eq:dyn-f} which involve unknown parameter $\alpha(t)$.
We apply a continuous-discrete Kalman filter to the model \eqref{eq:smoother}
which produces an estimate $\hat{x}_f(t)$.
The parameter $\kappa$ is chosen to maximize the marginal likelihood of the Kalman
filter based on a set of preliminary data as described in \cite{asswad_ecc2024,pavlou_2022}.

\subsection{Asymptotic observer}\label{subsec:asymptotic-observer}

We propose the following simple observer for the unmeasured
coordinates $(\sigma,\xi)$ with the same dynamics as
{\eqref{eq:z-dyn-sig}--\eqref{eq:z-dyn-xi}}
\begin{subequations}\label{eq:dyn-hat}
\begin{align}
    \dot{\hat\sigma}&=d(t)(\Sin-\hat\sigma),\label{eq:dyn-sigma-hat}\\
    \dot{\hat\xi}&=r(\hat\sigma,\hat\xi,\hat f)-d(t)\hat\xi,\label{eq:dyn-xi-hat}
\end{align}
\end{subequations}
where $\hat f(t)$ is obtained continuous reconstruction of the fluorescence
measurements.

We now investigate the convergence of $\hat{z}$ to $z$.
\begin{notation}
We denote by $e_{v}=\hat{v}-v$ the estimation error for any time-varying variable
$v(t)$ estimated by $\hat{v}(t)$.
\end{notation}

Considering the estimation error $e_\sigma=\hat\sigma-\sigma$, from \eqref{eq:z-dyn-sig} and \eqref{eq:dyn-sigma-hat}, the error's trajectory satisfies
\begin{equation}\label{eq:sigma-error}
e_\sigma(t)=e_\sigma(0)e^{-D(t)}
\quad\text{with}~D(t)=\int_0^t d(\tau)\,\dtau.
\end{equation}

Similarly, we define the estimation error $e_\xi=\hat\xi-\xi$.
Let $G(z)=r(z)-d(t)\xi$,  then the error dynamics can be expressed as
\begin{equation}\label{eq:xi-error-G}
\dot{e}_\xi=G(\hat{z})-G(z)=G(z+e_z) - G(z).
\end{equation}
By defining $g(\theta)=G(z+\theta e_z)$ for $\theta\in[0,1]$,
the fundamental theorem of calculus gives
\begin{align}
\dot{e}_\xi &= g(1) - g(0) = \int_0^1 g'(\theta)\dtheta\notag\\
\dot{e}_\xi &=A(t)e_\xi + B(t)e_\sigma + C(t)e_f,\label{eq:xi-error}
\end{align}
where
\begin{subequations}\label{eq:ABC}
\begin{align}
A(t)&=\int_0^1\bb{\mu(s_\theta)-d(t)-\frac{\mu'(s_\theta)b_\theta}{\gamma}}\dtheta,\label{eq:A}\\
B(t)&=\int_0^1\mu'(s_\theta)b_\theta\,\dtheta,\label{eq:B}\\
C(t)&=-\frac{1}{\beta}\int_0^1\mu(s_\theta)\,\dtheta,\label{eq:C}
\end{align}
\end{subequations}
with
\begin{equation*}
s_\theta=s+\theta\bb{e_\sigma-\frac{e_\xi}{\gamma}}, \quad
b_\theta=b+\theta\bb{e_\xi-\frac{e_f}{\beta}}.
\end{equation*}

\begin{proposition}\label{prop:convergence}
For bounded measurement error $\abs{e_f(t)}\leq\eps_f$, the estimation error
$e_\sigma(t)$ converges to zero and $e_\xi(t)$ is ultimately bounded with
$\limsup_{t\to\infty}\abs{e_\xi(t)}\leq k\eps_f$ for some $k\geq0$,
under the following conditions:
\begin{enumerate}
    \item[(i)] $D(t)\rightarrow\infty$ as $t\rightarrow\infty$,
    \item[(ii)] There exist $M\geq 1$ and $\lambda>0$ such that 
    \begin{equation}\label{eq:integral-criterion}
    \int_\tau^t A(u)\du \leq \ln M - \lambda (t-\tau),\quad t\geq\tau\geq0.
    \end{equation}
\end{enumerate}
\end{proposition}

\begin{proof}
The first condition immediately implies $e_\sigma(t)\rightarrow0$.
For the $\xi$-error, exact integration of $\eqref{eq:xi-error}$ gives for $t\geq 0$,
\begin{multline*}
e_\xi(t)=\exp\pp{\int_0^tA(u)\du}e_\xi(0) \\+
\int_0^t \exp\pp{\int_\tau^tA(u)\du}
\bb{B(\tau)e_\sigma(\tau) + C(\tau)e_f(\tau)}\dtau.
\end{multline*}
Let $b_M=\max_{t\geq0}\{b(t),\,\hat{\xi}(t)-\hat{f}(t)/\beta\}$, $L_\mu$ the Lipschitz constant of $\mu$, we have $\abs{B(t)}\leq L_\mu b_M\eqcolon B_0$ for all admissible trajectories.
Furthermore, $\abs{C(t)}\leq\mumax/\beta\eqcolon C_0$.
Using condition (ii), the $\xi$-error is bounded as follows:
\begin{equation*}\label{eq:sigma-error-bound}
\begin{aligned}
\abs{e_\xi(t)} \leq M e^{-\lambda t}\abs{e_\xi(0)}
&+ M B_0\int_0^t e^{-\lambda(t-\tau)} \abs{e_\sigma(\tau)}\dtau\\
&+ M C_0\int_0^t e^{-\lambda(t-\tau)} \abs{e_f(\tau)}\dtau.
\end{aligned}
\end{equation*}
The first term vanishes exponentially.
The second term vanishes as well since we've established that $e_\sigma(t)\to0$.
We therefore have from $\abs{e_f(t)}\leq\eps_f$ that
\begin{equation}
\limsup_{t\to\infty}\abs{e_\xi(t)}\leq \frac{M C_0}{\lambda}\eps_f,
\end{equation}
which concludes the proof.
\end{proof}

\begin{remark}
For ideal measurements $(e_f=0)$, the estimation error $e_z(t)$ converges
to zero, and the zero-error set is positively invariant.
Hence,  \eqref{eq:dyn-hat} defines an asymptotic observer
(\textit{i.e.} detector) in the sense defined in \cite{besancon_2007}.
\end{remark}

\begin{remark}
The observer is exponentially convergent if $d(t)$ is chosen such that
(i) $d(t)\geq d_0>0$, and (ii) ${A(t)\leq -\lambda<0}$.
The proof is omitted for brevity.
\end{remark}

\subsection{Recovering the full state $\hat{x}$ and resource allocation $\hat{\alpha}$}\label{subsec:x-alpha-reconstruction}

The original states are reconstructed from the inverse transformation $\hat{x}=\phi^{-1}(\hat{z})$.
The corresponding estimation errors satisfy $e_s=e_\sigma-e_\xi/\gamma$ and
$e_b=e_\xi-e_f/\beta$. Consequently, Proposition~\ref{prop:convergence}
guarantees asymptotic convergence of $\hat s$ and $\hat b$ for ideal
fluorescence reconstruction.

We estimate the total growth rate as $\hat r=\mu(\hat s)\hat b$.
From \eqref{eq:dyn-f}, the resource allocation factor is recovered as
\begin{equation}\label{eq:alpha-hat}
\hat\alpha(t)=\frac{\widehat{\dot f}(t)+d(t)\hat f(t)}{\beta\hat r(t)},
\end{equation}
where $\widehat{\dot f}$ is the second component of the Kalman estimate
$\hat x_f$, and \eqref{eq:alpha-hat} is defined for $\hat r(t)>0$.
Let $e_{\dot f}=\widehat{\dot f}-\dot f$.
The {$\alpha$-error} is given by
\begin{align*}
e_\alpha &= \hat\alpha - \alpha
= \frac{\widehat{\dot f}+d(t)\hat f}{\beta\hat r}
- \frac{\dot f+d(t) f}{\beta r}\\
&=\frac{r(\widehat{\dot f}-\dot f) + rd(t)(\hat f-f) + (r-\hat r)(\dot f + d(t)f)}{\beta r\hat{r}}\\
&=\frac{e_{\dot f}+d(t)e_f}{\beta\hat r}-\alpha\frac{\hat r-r}{\hat r}.
\end{align*}
Therefore, assuming that $d(t)$ is bounded and that $r(t)$ remains bounded away from zero, convergence of $\hat x$, $e_f$, and $e_{\dot f}$ implies convergence of $\hat\alpha$ to $\alpha$.
In practice, \eqref{eq:alpha-hat} can be saturated to $[0,1]$.
When $r(t)=0$, the allocation factor does not have any biological meaning and does not influence fluorescent protein synthesis, therefore cannot be reconstructed.

\section{Interval observer}\label{sec:interval-observer}

The observer presented in Section~\ref{sec:pipeline} assumes that the specific growth rate $\mu$ is known. In practice, the Monod parameters are subject to uncertainty.
In the spirit of \cite{gouze_2000,rapaport_2003}, we construct an interval observer that encloses the transformed state $z$ for bounded kinetic parameters and fluorescence measurements.

We assume that
$\mumax\in[\mumax^-,\mumax^+]$ and
$k_s\in[k_s^-,k_s^+]$, with strictly positive lower bounds.
Since the Monod function is increasing in $\mumax$ and decreasing in
$k_s$, we define
\begin{equation}\label{eq:mu-interval}
\mu^-(s)=\frac{\mumax^-s}{k_s^++s},\qquad
\mu^+(s)=\frac{\mumax^+s}{k_s^-+s},
\end{equation}
which satisfy $\mu^-(s)\leq\mu(s)\leq\mu^+(s)$ for $s\geq0$.
We further assume that a continuous fluorescence enclosure
$f^-(t)\leq f(t)\leq f^+(t)$ represents the fluorescence measurement uncertainty.

Let $[\sigma^-,\sigma^+]$ and $[\xi^-,\xi^+]$ denote the intervals
associated with the unmeasured transformed states. The conservation
coordinate is bounded through
\begin{align}
\dot\sigma^-&=d(t)(\Sin-\sigma^-),\label{eq:interval-sigma-lo}\\
\dot\sigma^+&=d(t)(\Sin-\sigma^+).\label{eq:interval-sigma-hi}
\end{align}
For initial bounds $\sigma^-(0)\leq\sigma(0)\leq\sigma^+(0)$,
these dynamics preserve the enclosure. Furthermore, the interval width
$\delta_\sigma=\sigma^+-\sigma^-$ satisfies
\begin{equation}\label{eq:interval-sigma-width}
\delta_\sigma(t)=\delta_\sigma(0)e^{-D(t)},
\end{equation}
and therefore converges to zero when $D(t)\to\infty$.

To construct the $\xi$ interval, we use the facts that
$\partials{r}{\sigma}=\mu'(s)b\geq0$ and
$\partials{r}{f}=-\mu(s)/\beta\leq0$ on the domain $\X$.
We extend the growth term to nonphysical interval endpoints,
\textit{i.e.} beyond $\phi(\X)$,
by using $[v]_+=\max\cb{0,v}$, and define
\begin{equation}\label{eq:interval-field}
G^\pm(\sigma,\xi,f)=
\mu^\pm\pp{\bb{\sigma-\xi/\gamma}_+}
\bb{\xi-f/\beta}_+-d(t)\xi.
\end{equation}
The bounding dynamics are
\begin{align}
\dot\xi^-&=G^-(\sigma^-,\xi^-,f^+),\label{eq:interval-xi-lo}\\
\dot\xi^+&=G^+(\sigma^+,\xi^+,f^-).\label{eq:interval-xi-hi}
\end{align}

\begin{proposition}\label{prop:interval-enclosure}
Suppose $\sigma^-(0)\leq\sigma(0)\leq\sigma^+(0)$ and
$\xi^-(0)\leq\xi(0)\leq\xi^+(0)$. If the fluorescence
and kinetic bounds are valid, the solutions of
\eqref{eq:interval-sigma-lo}--\eqref{eq:interval-xi-hi} satisfy
$\sigma^-(t)\leq\sigma(t)\leq\sigma^+(t)$ and
$\xi^-(t)\leq\xi(t)\leq\xi^+(t)$ for all times for which
the solutions exist.
\end{proposition}

\begin{proof}
The $\sigma$ enclosure follows directly from
\eqref{eq:interval-sigma-width}. Consider a possible crossing of the
lower $\xi$ bound, where $\xi^-=\xi$. Since
$\sigma^-\leq\sigma$ and $f^+\geq f$, the nonnegative substrate
and biomass terms in $G^-$ do not exceed their true values.
Together with $\mu^-\leq\mu$, this gives $\dot\xi^-\leq\dot\xi$.
Similarly, at $\xi^+=\xi$, we have $\dot\xi^+\geq\dot\xi$.
The scalar comparison principle therefore preserves the enclosure.
\end{proof}

We now investigate the convergence of the interval widths.
Let $\delta_\sigma=\sigma^+-\sigma^-$,
$\delta_\xi=\xi^+-\xi^-$, and $\delta_f=f^+-f^-$.
Subtracting \eqref{eq:interval-xi-lo} from \eqref{eq:interval-xi-hi} gives
\begin{equation}
\dot\delta_\xi = G^+(\sigma^+,\xi^+,f^-) -G^-(\sigma^-,\xi^-,f^+).
\end{equation}
We add and subtract $G^-(\sigma^+,\xi^+,f^-)$ to separate the effects of the interval endpoints and the uncertainty in the Monod parameters:
\begin{equation}\label{eq:interval-width-split}
\dot\delta_\xi = G^-(\sigma^+,\xi^+,f^-) - G^-(\sigma^-,\xi^-,f^+) +\delta_\mu(t),
\end{equation}
where
\begin{equation}\label{eq:interval-param-forcing}
\delta_\mu(t)=\bb{\mu^+(s_I)-\mu^-(s_I)}b_I\geq0,
\end{equation}
with $s_I=\bb{\sigma^+-\xi^+/\gamma}_+$ and
$b_I=\bb{\xi^+-f^-/\beta}_+$.

To investigate the first difference, we define
$z^-=(\sigma^-,\xi^-,f^+)^\top$ and
$z^+=(\sigma^+,\xi^+,f^-)^\top$, and consider
the line segment $z_\theta=z^-+\theta(z^+-z^-)$ for
$\theta\in[0,1]$. We have
\begin{equation}
z^+-z^-=
\bb{\delta_\sigma,\delta_\xi,-\delta_f}^\top.
\end{equation}
By applying the same reasoning as in Section~\ref{subsec:asymptotic-observer},
we rewrite \eqref{eq:interval-width-split} as
\begin{equation}\label{eq:interval-width-dyn}
\dot\delta_\xi=A^-(t)\delta_\xi+B^-(t)\delta_\sigma+C^-(t)\delta_f+\delta_\mu(t),
\end{equation}
with $A^-$, $B^-$, and $C^-$ having similar respective expressions as
$A$, $B$, and $C$ in \eqref{eq:ABC} replacing $\mu$ with $\mu^-$,
evaluated on the segment $z_\theta$.

\begin{proposition}\label{prop:interval-width}
Let $\eps_\mu=\sup_{s\geq0}\bb{\mu^+(s)-\mu^-(s)}$.
For bounded fluorescence interval width $\delta_f(t)\leq\eps_f$,
the interval width $\delta_\sigma(t)$ converges to zero and $\delta_\xi(t)$
is ultimately bounded by
\begin{equation}\label{eq:interval-width-limsup-k}
\limsup_{t\to\infty}\delta_\xi(t) \leq k_1\eps_f+k_2\eps_\mu,
\end{equation}
for some $k_1,k_2\geq0$, under the analogous conditions to those of
Proposition~\ref{prop:convergence}, \textit{i.e.} $D(t)\to\infty$
and $A^-(t)$ satisfying \eqref{eq:integral-criterion}.
\end{proposition}
\begin{proof}
First, we have from \eqref{eq:interval-sigma-width} that $\delta_\sigma(t)\to0$.
Since the extension \eqref{eq:interval-field} is locally Lipschitz,
the same argument holds across saturation boundaries, with derivatives understood
almost everywhere along the segment.
This implies that $\abs{B^-}(t)\leq B_0^-$ and $\abs{C^-}(t)\leq C_0^-$
where $B_0^-=L_{\mu-}b_M$
with $L_{\mu^-}$ the Lipschitz constant of $\mu^-$, $b_M=\sup_{t\geq0} b_I(t)<\infty$, 
and $C_0^-=\mumax^-/\beta$.
Moreover, we have $0\leq\delta_\mu(t)\leq b_M\eps_\mu$
from \eqref{eq:interval-param-forcing}.
Similarly to the proof of Proposition~\ref{prop:convergence}:
through exact integration of \eqref{eq:interval-width-dyn},
using \eqref{eq:integral-criterion} for $A^-$, and the established bounds
on $B^-$, $C^-$, and $\delta_\mu$, we obtain
\begin{align}\label{eq:interval-width-bound}
\delta_\xi(t)\leq{}&
M e^{-\lambda t}\delta_\xi(0)
+M B_0^-\int_0^t e^{-\lambda(t-\tau)}\delta_\sigma(\tau)\dtau \notag\\
&+\frac{M}{\lambda}
\pp{C_0^-\eps_f+b_M\eps_\mu}
\pp{1-e^{-\lambda t}}.
\end{align}
The first term vanishes exponentially.
Having established $\delta_\sigma(t)\to0$, its convolution with the decaying exponential kernel also vanishes.
We finally have
\begin{equation}\label{eq:interval-width-limsup}
\limsup_{t\to\infty}\delta_\xi(t)
\leq\frac{M}{\lambda}
\pp{C_0^-\eps_f+b_M\eps_\mu}.
\end{equation}
\end{proof}

\section{Simulation results and discussion}\label{sec:results}

\begin{table}[b]
\centering
\caption{Model parameters and operating conditions.}
\label{tab:simulation-parameters}
\renewcommand{\arraystretch}{1.08}
\begin{tabular}{LLL}
\hline
\multicolumn{3}{l}{\text{Model parameters}} \\
\hline
\gamma  & 0.45 & \gperg \\
\mumax  & 0.7  & \perhr \\
k_s     & 2    & m\gperL \\
\beta   & 0.8  & \gperg \\
\hline
\multicolumn{3}{l}{\text{Operating conditions}} \\
\hline
s(0)           & 0.0  & \gperL \\
b(0)           & 1.0  & \gperL \\
f(0)           & 0.0  & \gperL \\
\Sin           & 2.0  & \gperL \\
d_0            & 1.3  & \perhr \\
d^\star            & 0.15 & \perhr \\
\tswitch       & 3    & h \\
\alpha_{\max}  & 0.3  & \\
\hline
\end{tabular}
\end{table}

In this section, the proposed observers are evaluated on the bioreactor model \eqref{eq:dyn} over 60 hours for the biologically relevant parameters and initial states shown in Table~\ref{tab:simulation-parameters}.
The code used to generate all numerical results presented in this paper is publicly available in an open-source repository at \href{https://github.com/rand-asswad/fluomark}{\texttt{github.com/rand-asswad/fluomark}}.
The bioreactor dilution rate is chosen as
\begin{equation}\label{eq:dilution-simulation}
d(t)=\begin{cases}
d_0, & 0\leq t<\tswitch,\\
d^\star, & t\geq\tswitch,
\end{cases}
\end{equation}
with $d_0 > d^\star$.
The motivation for this input is discussed further below.
Furthermore, we chose to model the \textit{unknown} resource allocation factor $\alpha(t)$ as gradually approaching $\alpha_{\max}$ when optogenetic activation is triggered.
To represent this phenomenon, in the absence of validated biological modeling, we use a logistic function
\begin{equation}\label{eq:alpha-simulation}
\alpha(t)=\frac{\alpha_{\max}}
{1+e^{-\rho(t-t_\alpha)}},
\end{equation}
where $t_\alpha=24\,h$ is the inflection time and
$\rho=0.25~\perhr$ determines the steepness of the transition.

\begin{figure*}[t]
    \centering
    \includegraphics[width=\linewidth]{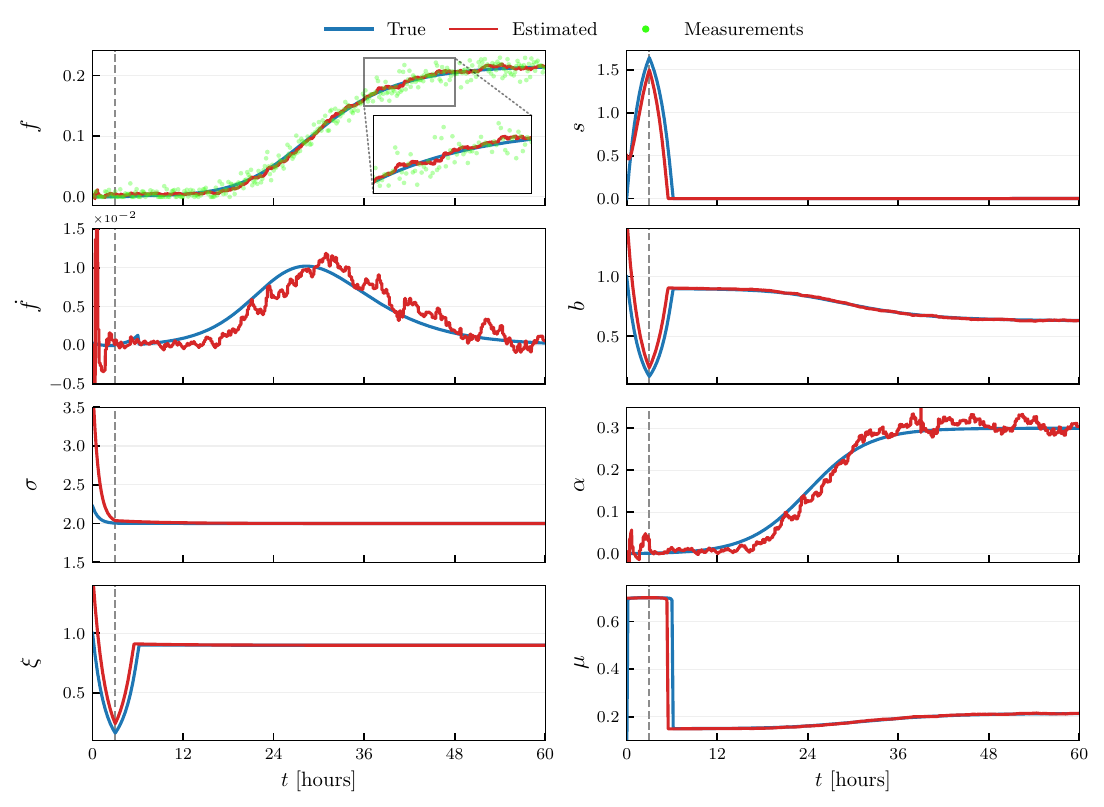}
    \caption{True and estimated trajectories of the fluorescent protein concentration and its derivative, transformed states, substrate and biomass concentrations, resource allocation factor, and specific growth rate. Fluorescence measurements are corrupted by Gaussian noise. The vertical dashed line indicates the dilution switching time $t_{\mathrm{switch}}$.}
    \label{fig:observer-trajectories}
\end{figure*}

For the point observer pipeline presented in Section~\ref{sec:pipeline},
fluorescence is sampled every 10 minutes with an additive independent
Gaussian measurement noise of standard deviation $0.01~\gperL$.
The Kalman filter is calibrated by maximum likelihood on preliminary measurements with the same noise level, giving $\hat\kappa=1.157413\times10^{-3}$. The resulting state and allocation estimates are presented in Figure~\ref{fig:observer-trajectories}.

\begin{figure}[b]
    \centering
    \includegraphics[width=\columnwidth]{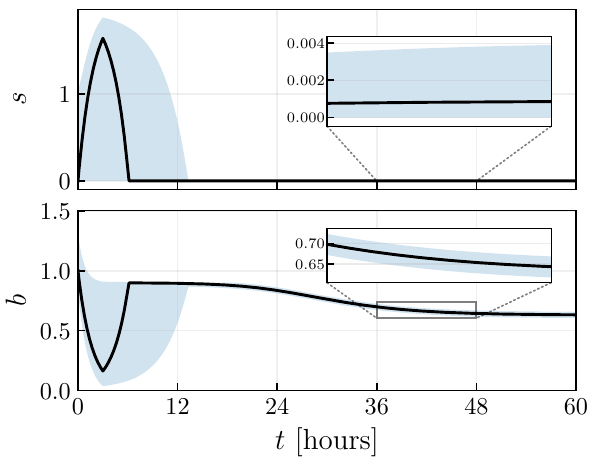}
    \caption{Interval estimation of substrate and biomass concentrations $[\gperL]$ under uncertainty in the Monod parameters and fluorescence measurements. True trajectories are shown in black, and the shaded regions represent the estimated intervals.}
    \label{fig:interval-observer}
\end{figure}

For the interval observer of Section~\ref{sec:interval-observer}, we consider
kinetic uncertainty $\mumax\in[0.5,0.9]~\perhr$ and $k_s\in[1,5]~m\gperL$.
The fluorescence enclosure is prescribed from the simulated trajectory as
\begin{equation}\label{eq:fluorescence-enclosure-simulation}
f^-(t)=[f(t)-\eps_f/2]_+,\qquad
f^+(t)=f(t)+\eps_f/2,
\end{equation}
so that $\delta_f(t)\leq\eps_f$ with $\eps_f=0.04~\gperL$ to emulate measurement uncertainty,
chosen such that the saturated noisy measurements $y_k$ belong to the interval
$[f^-(t_k),f^+(t_k)]$ with approximately $95\%$ probability since $\eps_f/2$ is twice the standard deviation of the measurement noise.
The observer is initialized with
\begin{equation}\label{eq:initial-x0-interval}
s(0)\in[0,0.3],\qquad
b(0)\in[0.85,1.15],
\end{equation}
so that $\delta_s(0)=\delta_b(0)=0.3~\gperL$, which produces initial interval widths of
$\delta_\sigma(0)\approx 1.022\gperL$ and $\delta_\xi(0)\approx0.325\gperL$
for the transformed coordinates.
Figure~\ref{fig:interval-observer} shows the resulting state enclosures for the unmeasured states $s$ and $b$.

\pagebreak
Figures \ref{fig:interval-observer} and \ref{fig:observer-trajectories}
illustrate the performance of both observers under the chosen operating conditions.
Unlike conventional output-injection observers, the proposed estimators do not admit an adjustable correction gain. Their convergence is instead governed by the bioreactor dynamics, which depend on the dilution rate $d$ and resource allocation factor $\alpha$.
We investigate the influence of these quantities on convergence, focusing on the point observer.

For estimation of $\sigma(t)$, it is clear from \eqref{eq:sigma-error} that higher $d(t)$ accelerate the observer's convergence. Nevertheless, its role with respect to the estimation of $\xi(t)$ is less explicit.
Looking at its error dynamics in \eqref{eq:xi-error}, $d$ appears in \eqref{eq:A} defining $A(t)$. However, it implicitly influences the segment $z_\theta=z+\theta e_z$ joining the true and estimated states, along which the integrals $A(t)$, $B(t)$, and $C(t)$ are evaluated.
Therefore, higher values of $d$ would have different effects depending on $z$.
That being said, since the Monod law is increasing, choosing $d>\mumax$ guarantees that
$c(z,d)<0$ where
\begin{equation}\label{eq:contraction-coefficient}
c(z,d)=\frac{\partial G}{\partial\xi}=\mu(s)-d-\frac{\mu'(s)b}{\gamma}.
\end{equation}
Recall that coefficient $A(t)$ is obtained by averaging
$c(z,d)$ along the segment $z_\theta$ for $\theta\in[0,1]$.

\begin{figure}[!t]
    \centering
    \includegraphics[width=\columnwidth]{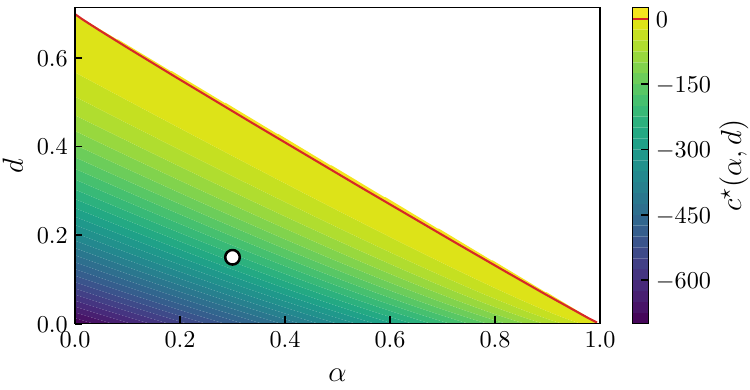}
    \caption{Equilibrium contraction coefficient $c^\star(\alpha,d)$ as a function of resource allocation $\alpha$ and dilution rate $d$. The zero-level contour $c^\star=0$ separates locally contracting and noncontracting operating equilibria, while the washout boundary $d=(1-\alpha)\mu(\Sin)$ delimits the region of positive equilibria. The marker indicates the operating point $(\alpha_{\max}, d^\star)$.}
    \label{fig:contraction-eq}
\end{figure}

Examining the system's dynamics \eqref{eq:dyn} and the system analysis provided in \cite{asswad_ecc2024}, if $d\geq\dwash(\alpha)=(1-\alpha)\mu(\Sin)$ then the system
is driven to a washout equilibrium $(\Sin,0,0)$.
Otherwise, the system converges towards a positive equilibrium
$x^\star=(s^\star,b^\star,f^\star)$ with
\begin{equation}\label{eq:positive-equilibrium}
s^\star=\mu^{-1}\pp{\frac{d}{1-\alpha}},\quad
b^\star=\gamma(1-\alpha)(s_{\rm in}-s^\star).
\end{equation}
\noindent
It is worth noting from \eqref{eq:phi} and \eqref{eq:z-dyn-sig} that increasing $d$
accelerates convergence of the state $x$ into the invariant set $\cb{x\in\X,\,\phi_1(x)=s+b/\gamma+f/(\beta\gamma)=\Sin}$, which is not lost
when $d$ switches to a lower value.
In fact, direct integration of \eqref{eq:z-dyn-sig} for $d(t)$ defined in \eqref{eq:dilution-simulation} gives for $t\geq\tswitch$,
\begin{equation}
    \sigma(t)=\Sin+e^{-d_0\tswitch}e^{-d^\star(t-\tswitch)}(\sigma(0)-\Sin).
\end{equation}
The strategy of choosing a large $d_0$ decreases the term $e^{-d_0\tswitch}$
before switching to the target dilution rate $d^\star$ which is chosen such that
$d^\star<\dwash(\alpha_{\max})$.
We also ensure local contraction at the operating equilibrium corresponding to $d^\star$,
which can be explicitly characterized at $x^\star$ from \eqref{eq:contraction-coefficient} and \eqref{eq:positive-equilibrium} as
\begin{equation}\label{eq:cstar-simulation}
c^\star(\alpha,d)=\alpha\mu(s^\star)-(1-\alpha)\mu'(s^\star)(s_{\rm in}-s^\star),
\end{equation}
which is shown in Figure~\ref{fig:contraction-eq} for the model parameters.
We notice that the zero level set of $c^\star(\alpha,d)$ is very close to the washout
boundary.

\begin{figure}[!t]
    \centering
    \includegraphics[width=\columnwidth]{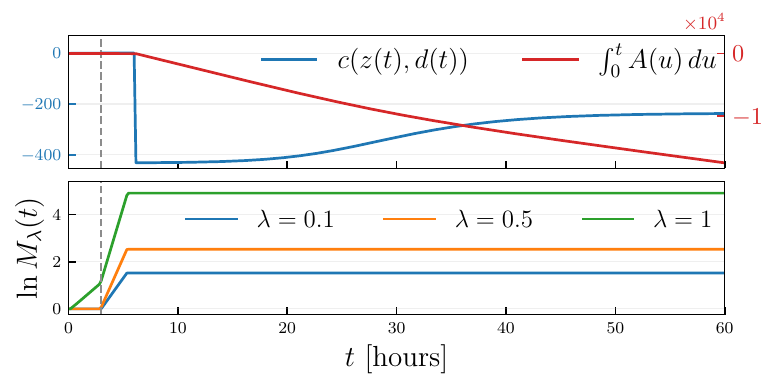}
    \caption{Local contraction coefficient $c(z(t),d(t))$ and cumulative integral of $A(t)$ along the simulated trajectories (top). Minimum value of $\ln M_\lambda(t)$ satisfying the accumulated-contraction condition over $[0,t]$ for different values of $\lambda$ (bottom). The vertical dashed line indicates the dilution switching time.}
    \label{fig:contraction}
\end{figure}

Moreover, Figure~\ref{fig:contraction} shows the values of $c(z(t),d(t))$ along
the system's trajectory describing contraction along the true trajectory.
In contrast, the integral condition \eqref{eq:integral-criterion} concerns
the finite estimation error and does not require $A(t)$ to be negative
at every instant but only that constants $M>1$ and $\lambda>0$ exist
to bound the integral of $A(t)$ under, which is also shown on the top row of the same figure.
The lower panel shows the lowest value $M$ for a fixed $\lambda$ for which the condition
is satisfied at time $t$, if $M_\lambda$ keeps growing it means that the condition was
violated for the previous value and needed to be increased, the fact that $M$ stabilizes
ensures that the condition is verified for all $t\in[0,60]$ hours.

An analogous analysis can be carried out for the interval observer, whose interval-width dynamics satisfy an accumulated-contraction condition of the same form, with coefficients determined by the bounding kinetics.

\section{Conclusions}\label{sec:conclusions}

In this work, we investigated online state estimation of microbial growth dynamics from fluorescence measurements under unknown and time-varying resource allocation. Exploiting the system's conservation properties, we developed an asymptotic observer and an interval observer accounting for uncertainty in the growth kinetics. Sufficient conditions for convergence and ultimate boundedness were established, and numerical simulations demonstrated reliable state reconstruction despite the unknown resource allocation factor. We further investigated the influence of the dilution rate on observer convergence and illustrated how a suitable dilution strategy can significantly accelerate the estimation transient.

Several perspectives follow from this work. Since the convergence conditions of the asymptotic observer do not require the growth rate to be monotonically increasing, an extension to nonmonotonic growth laws accounting for substrate inhibition, such as Haldane kinetics, is worth investigating. The interval observer could also be extended to such kinetics by adapting the bounding construction, following approaches such as those proposed by Rapaport and Dochain \cite{rapaport_2005}. Furthermore, reliable reconstruction of the biological states and the resource allocation factor opens the way to state-feedback control strategies involving both the dilution rate and optogenetic activation. This is particularly relevant to microbial consortia in bioreactors, such as those considered in \cite{asswad_automatica2026}.

\section*{Appendix}

\begin{figure}[b]
    \centering
    \includegraphics[width=\columnwidth]{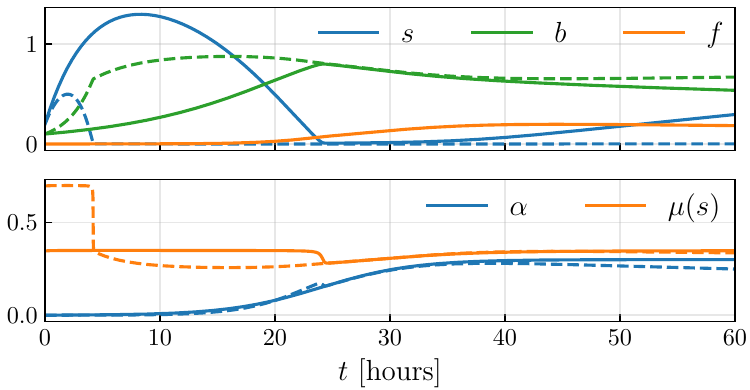}
    \caption{Illustration of the non-identifiability result in Proposition~\ref{prop:non-identifiability}.
    Two distinct growth functions and resource allocation trajectories produce identical fluorescence measurements despite different substrate and biomass trajectories. Solid and dashed lines correspond to the growth functions $\mu_1$ and $\mu_2$, respectively.}
    \label{fig:nonidentifiability}
\end{figure}

We illustrate Proposition~\ref{prop:non-identifiability} by considering two distinct Monod growth functions,
$$
\mu_1(s)=\frac{\mu_{\max}}{2}\frac{s}{k_s+s},
\qquad
\mu_2(s)=\mu_{\max}\frac{s}{k_s/2+s},
$$
Both systems are initialized at $x(0)=(0.2,0.1,0)^\top$, with $d=0.25~\perhr$.
The rest is taken from Table~\ref{tab:simulation-parameters}.
Following the construction in Proposition~\ref{prop:non-identifiability}, the resource allocation factors are chosen to produce identical fluorescence synthesis rates. Figure~\ref{fig:nonidentifiability} shows that the resulting fluorescence trajectories coincide, while the substrate, biomass, and resource allocation trajectories differ while remaining admissible.

\bibliography{refs.bib}
\bibliographystyle{IEEEtran}

\end{document}